\documentclass[12pt,reqno,a4paper]{amsart}

\usepackage{amsfonts,amsmath,amssymb,amsthm}
\usepackage{mathrsfs}
\usepackage{xcolor}
\usepackage{a4wide}

\allowdisplaybreaks[4]
\usepackage{enumitem}

\usepackage[english]{babel}
\usepackage{hyperref}
\hypersetup{
  pdftitle={The Hall--Littlewood lattice in the principal realization of A\string_(n-1)\string^(1)},
  pdfauthor={Huimin Gao, Naihuan Jing and Ning Liu},
  pdfkeywords={Hall--Littlewood functions; roots of unity; affine Lie algebras; principal realization; integral lattices; Schur Q-functions; spin representations},
  colorlinks=true,
  linkcolor=blue,
  citecolor=magenta,
  urlcolor=cyan
}

\theoremstyle{plain}
\newtheorem{theorem}{Theorem}[section]
\newtheorem{mainthm}{Theorem}
\newtheorem{proposition}[theorem]{Proposition}
\newtheorem{lemma}[theorem]{Lemma}
\newtheorem{corollary}[theorem]{Corollary}
\theoremstyle{definition}
\newtheorem{example}[theorem]{Example}
\theoremstyle{remark}
\newtheorem{remark}[theorem]{Remark}
\newtheorem*{remark*}{Remark}

\numberwithin{equation}{section}

\newcommand{\Z}{\mathbb Z}
\newcommand{\Q}{\mathbb Q}
\newcommand{\C}{\mathbb C}
\newcommand{\KK}{\mathcal K}
\newcommand{\LL}{\mathcal L}

\newcommand{\tr}{\operatorname{tr}}
\newcommand{\CReg}{\operatorname{CReg}}
\newcommand{\Reg}{\operatorname{Reg}}

\title[The Hall--Littlewood lattice in the principal realization]
{The Hall--Littlewood lattice in the principal realization of $A_{n-1}^{(1)}$}

\author{Huimin Gao}
\address{Shenzhen International Center for Mathematics, Southern University of Science and Technology, Shenzhen, China}
\email{12431006@mail.sustech.edu.cn}
 
\author{Naihuan Jing}
\address{Department of Mathematics, North Carolina State University, Raleigh, NC 27695, USA}
\email{jing@ncsu.edu}

\author{Ning Liu}
\address{School of Mathematics, Hefei University of Technology, Hefei 230009, China}
\email{mathliu123@outlook.com}


\date{}

\begin{document}

\begin{abstract}
We study the Kostant--Garland lattice in the principal realization of
the level-one basic module of \(\widehat{\mathfrak{sl}}_n\). We show
that, over a localization of the cyclotomic integers, the nonzero
Hall--Littlewood \(Q\)-functions at a primitive \(n\)-th root of unity
form a basis of this lattice if and only if \(n\) is invertible. The
lattice is then self-dual with respect to the contravariant form. When
\(n\) is prime, we identify the Kostant--Garland lattice over the
cyclotomic integers, without inverting \(n\), with the contravariant
dual of the Hall--Littlewood lattice. For \(n=2\), we obtain the
corresponding results for Schur \(Q\)-functions and interpret
multiplication by the one-row Schur \(Q\)-functions in terms of spin
induction after inverting two.
\end{abstract}

\maketitle

\section{Introduction}

The principal realization of the level-one basic module of
\(\widehat{\mathfrak{sl}}_n\) identifies its underlying vector space
with a polynomial algebra in the power sums of degrees not divisible by
\(n\) \cite{KKLW}.  On the Lie algebra side the basic module has a
distinguished lattice, obtained by applying the divided powers of the
Chevalley generators to a highest-weight vector.  Which symmetric
functions form a basis of this lattice?
At a primitive \(n\)-th root of unity the nonzero Hall--Littlewood
\(Q\)-functions form a basis over the cyclotomic field
\cite[Chapter~III, \S7, Example~7]{Macdonald}.  The existence of a
basis over the cyclotomic field, however, does not determine the
integral lattice generated by the Chevalley divided powers.

In the homogeneous realization of the level-one
\(U_q(\widehat{\mathfrak{sl}}_2)\)-modules, Jing \cite{Jing2000} showed
that the divided powers of the Drinfeld generators preserve a lattice
with a Schur basis.  For quantum affine algebras of ADE type, Chari
and Jing \cite{ChariJing} identified Lusztig's lattice in the basic
module with the tensor product of an integral Heisenberg lattice and
the twisted group algebra of the root lattice.  Huang and Jing
\cite{HuangJing} proved that the Schur lattices of a lattice vertex
algebra and its irreducible modules are preserved by the divided
powers of the modes of an integral state of nonzero lattice degree.

In the principal realization, the natural symmetric functions are
instead the Hall--Littlewood \(Q\)-functions at roots of unity.  The
question is how their integral span is related to the lattice generated
by the Chevalley divided powers.  Over the cyclotomic integers the two
lattices differ already in principal degree \(n\).  We show that they agree
after inverting \(n\), and that this localization is necessary.
When \(n\) is prime, the affine lattice before inversion is the
contravariant dual of the \(Q\)-lattice.

Jiang and Jing \cite[Theorem~1.8]{JiangJing} compare Lusztig's
restricted form of a twisted quantum affine algebra with the form
generated by group-like toral elements and divided powers of real
Drinfeld current modes.  The two agree over \(\Z[q,q^{-1}]\) except
in type \(A_{2m}^{(2)}\), where infinitely many cyclotomic polynomials
must be inverted.
Here we compare lattices in the basic module of a classical affine
algebra.  The root of unity is the Hall--Littlewood parameter.

Fix \(n\geq2\) and a primitive \(n\)-th root of unity \(\zeta_n\).
Write \(O_n=\Z[\zeta_n]\), \(K_n=\Q(\zeta_n)\), and
\(O_n^\circ=O_n[1/n]\).  Let \(v_{\Lambda_0}\) be the highest-weight
vector of the basic module \(V_\Q(\Lambda_0)\) at the extending vertex.
We use the principal realization
\[
 V_{K_n}=K_n\otimes_\Q V_\Q(\Lambda_0)
        =K_n[p_m:m\geq1,\ n\nmid m],
\]
in which \(v_{\Lambda_0}=1\) and the creation mode of degree \(m\)
acts by multiplication by \((1-\zeta_n^m)p_m\).
The principal grading is given by \(\deg p_m=m\).
The contravariant form is the symmetric bilinear form for which the
simple Chevalley generators \(e_i\) and \(f_i\) are adjoint and the
highest-weight vector has norm one.

A partition is \(n\)-regular if each part occurs fewer than \(n\)
times.  Write \(\Reg_n(d)\) for the set of \(n\)-regular partitions
of \(d\) and \(\Reg_n\) for their union over \(d\geq0\).  We use
Macdonald's \(P\)- and \(Q\)-normalizations \cite[Chapter~III]{Macdonald}.
The two lattices we compare in \(V_{K_n}\) are
\[
 \KK_{n,O}=O_n\otimes_\Z U_\Z(\widehat{\mathfrak{sl}}_n^{\prime})v_{\Lambda_0},
 \qquad
 \LL_{n,O}=\bigoplus_{\lambda\in\Reg_n}O_n Q_\lambda(X;\zeta_n).
\]
Here \(U_\Z(\widehat{\mathfrak{sl}}_n^{\prime})\) is the divided-power form
of Kostant and Garland \cite{Kostant,Garland,Mitzman}.  The lattice
on the right comes from the algebra of symmetric functions at a root
of unity studied by Morris and Totaro \cite{Morris,Totaro}.  Write
\(\KK_n^\circ\) and \(\LL_n^\circ\) for the extensions to \(O_n^\circ\).
For a graded lattice \(N\) over \(S=O_n\) or \(O_n^\circ\), we take the
dual for the contravariant form over the same ring:
\[
 N^\#(d)=\{v\in V_{K_n}(d):(v,N(d))\subseteq S\},\qquad
 N^\#=\bigoplus_{d\geq0} N^\#(d).
\]

The regular Hall--Littlewood \(P\)- and \(Q\)-functions are dual with
respect to the specialized Hall--Littlewood scalar product.  The
contravariant form on the basic module, however, is different.  To
obtain the dual basis for this form, we make a change of variables
in the power sums.  Let
\(\tau=\tau_{\zeta_n}\) be the \(K_n\)-algebra automorphism of
\(V_{K_n}\) given by \(\tau(p_m)=(1-\zeta_n^m)p_m\) for \(n\nmid m\).
Then the element dual to \(Q_\lambda(X;\zeta_n)\) is
\(R_\lambda^{(n)}=\tau(P_\lambda(X;\zeta_n))\) for
\(\lambda\in\Reg_n\) (Lemma~\ref{lem:localized-reduced-dual}).

\begin{mainthm}[The localized Hall--Littlewood lattice]
\label{thm:intro-localized-lattice}
For every \(n\geq2\),
\[
 \KK_n^\circ=(\KK_n^\circ)^\#
 =\LL_n^\circ=(\LL_n^\circ)^\#
 =\bigoplus_{\lambda\in\Reg_n} O_n^\circ R_\lambda^{(n)} .
\]
\end{mainthm}

The localization in Theorem~\ref{thm:intro-localized-lattice} is
best possible among localizations of \(O_n\).  In principal degree
\(n\), the Gram determinant of the regular \(Q\)-basis is \(1/n\)
(Proposition~\ref{prop:first-unlocalized-determinant}), whereas the
contravariant form takes integral values on the affine lattice.
Thus the two lattices agree over a localization of \(O_n\) if and
only if \(n\) is a unit there.  Theorem~\ref{thm:intro-localized-lattice}
also shows that all real-root divided powers and Cartan binomial
coefficients preserve the localized Hall--Littlewood lattice
(Corollary~\ref{cor:intro-localized-stability}).

What is the affine lattice before \(n\) is inverted?  When \(n=p\)
is prime, the answer is given by the dual basis.

\begin{mainthm}[The lattice at prime order]
\label{thm:intro-prime-lattice}
For every prime \(p\),
\[
 \KK_{p,O}=\LL_{p,O}^{\#}
 =\bigoplus_{\lambda\in\Reg_p} O_p R_\lambda^{(p)} .
\]
\end{mainthm}

The primality assumption enters through the Pieri coefficients used
to express the regular \(P\)-functions in terms of the one-row
functions: these coefficients are units whenever the relevant
multiplicities are positive and less than \(p\).  At composite order,
generation by the one-row functions may fail, as illustrated by
Example~\hyperlink{theorem.5.5}{5.5} for \(n=4\).

For \(n=2\) the principal realization is the polynomial algebra in
the odd power sums \cite{LW}.  The regular Hall--Littlewood
\(Q\)-functions specialize at \(-1\) to the Schur \(Q\)-functions
indexed by strict partitions.  Their lattice is the affine lattice
over \(\Z[1/2]\); over \(\Z\) it is their contravariant dual that
gives the affine lattice.  Under the spin characteristic map over
\(\Z[1/2]\), multiplication by the one-row Schur \(Q\)-function
\(Q_r\) corresponds to induction with the basic spin module of
degree \(r\).

The proofs of Theorems~\ref{thm:intro-localized-lattice}
and~\ref{thm:intro-prime-lattice} use the same family of multiplication
operators.  We first express the principal Heisenberg exponentials as
loop matrices in the standard level-zero representation.  We then lift
their Gauss factorizations to an integrable module \(M\).  On any
admissible \(\Z\)-form of \(M\) extended to \(O_n\), the cyclotomic
Heisenberg exponential \(\mathscr G_{M,1}(u)\) preserves the lattice
coefficientwise, and its nonconstant coefficients are divisible by
\(1-\zeta_n\) (Theorem~\ref{thm:intro-universal}\textup{(ii)}).
On the basic module, dividing the coefficient of \(u^r\) by
\(1-\zeta_n\) gives multiplication by \(R_{(r)}^{(n)}\) for \(r>0\).
Thus each of these operators preserves the affine lattice over \(O_n\).

After inverting \(n\), the products of these operators applied to the
vacuum span the \(Q\)-lattice.  Since this lattice is self-dual and
the contravariant form is integral on the affine lattice, the two
lattices coincide.  At prime order the Pieri rule instead gives
the inclusion \(\LL_{p,O}^{\#}\subseteq\KK_{p,O}\) without inverting
\(p\).  To prove equality we compare the discriminants in each
principal degree using the Cartan determinants of Hecke algebras
\cite{BK,BOS}.

The organization of this paper is as follows.
Sections~\ref{sec:principal-normalization} and~\ref{sec:gauss-factorizations}
give the principal coordinates and the factorization on integral
modules.  We prove Theorems~\ref{thm:intro-localized-lattice}
and~\ref{thm:intro-prime-lattice} in
Sections~\ref{sec:localized-lattice} and~\ref{sec:prime-HL},
respectively, and return to the Schur \(Q\)-lattice and spin induction in Section~\ref{sec:schur-spin}.

\section{The integral basic module and its principal realization}
\label{sec:principal-normalization}

We describe the integral basic module in the coordinates used to compare
it with the Hall--Littlewood lattice.  The matrix realization of the
principal Heisenberg modes also provides the operators used to preserve
the lattice in Section~\ref{sec:gauss-factorizations}.

\subsection{The affine integral form and the principal Heisenberg algebra}

Let \(\widehat{\mathfrak{sl}}_n\) denote the untwisted affine
Kac-Moody algebra of type \(A_{n-1}^{(1)}\), and let
\[
\widehat{\mathfrak{sl}}_n'
=
\mathfrak{sl}_n(\mathbb Q)\otimes_{\mathbb Q}
\mathbb Q[t,t^{-1}]
\oplus\mathbb Qc,
\]
be its derived subalgebra, where \(c\) is the canonical central element. Its central extension is determined
by the affine cocycle
\[
 \omega(A(t),D(t))
 :=\operatorname{Res}_{t=0}
   \operatorname{tr}\bigl(A'(t)D(t)\bigr)\,dt,
\]
so that the Lie bracket is given by
\begin{equation}\label{eq:affine-cocycle}
 [A(t),D(t)]_{\mathrm{aff}}
 =[A(t),D(t)]+\omega(A(t),D(t))c.
\end{equation}
Here \([A(t),D(t)]\) denotes the matrix commutator,
\(A'(t)=dA(t)/dt\), and the residue is the coefficient
of \(t^{-1}\) in the corresponding Laurent polynomial.
The degree derivation is not included.

For the affine Chevalley generators \(e_i,f_i,h_i\), \(0\le i<n\), put
\[
 e_i^{(r)}=\frac{e_i^r}{r!},\qquad f_i^{(r)}=\frac{f_i^r}{r!},\qquad
 \binom{h_i}{r}=\frac{h_i(h_i-1)\cdots(h_i-r+1)}{r!}\qquad(r\ge0).
\]
All three equal \(1\) for \(r=0\). Recall that they generate the Kostant-Garland form \(U_\Z=U_\Z(\widehat{\mathfrak{sl}}_n')\) over \(\Z\), and its Cartan part \(U_{\mathbb Z}^0\) is generated by
the binomials alone. For \(\eta=\sum_i a_i h_i\) in the Cartan
lattice \(\mathfrak h_\Z=\sum_i\Z h_i\), define \(\binom{\eta}{r}\) by
the same polynomial. With \(T\) a formal variable independent of \(t\),
the binomial identity gives
\begin{equation}\label{eq:Cartan-binomial-closure}
 \sum_{r\ge0}\binom{\eta}{r}T^r
 =\prod_i\left(\sum_{k\ge0}\binom{h_i}{k}T^k\right)^{a_i}\in U_\Z^0[[T]].
\end{equation}
Since each series on
the right-hand side has constant term \(1\), it is
invertible in \(U_\Z^0[[T]]\).
Thus \(\binom{\eta}{r}\in U_\Z^0\). Moreover, on an integral weight space of weight
\(\lambda\), the operator \(\binom{\eta}{r}\) acts as
multiplication by the integer \(\binom{\lambda(\eta)}{r}\).

Let \(E_{ij}\) denote the standard matrix units.
In the standard level-zero representation
\(\rho_{\mathrm{std}}\) on \(\Q[t,t^{-1}]^n\),
the loop algebra acts by matrix multiplication,
and the central element \(c\) acts trivially.
The Chevalley generators are realized as
\[
 e_i=E_{i,i+1},\qquad f_i=E_{i+1,i}
 \quad(1\leq i<n), \qquad e_0=tE_{n1},\qquad f_0=t^{-1}E_{1n}.
\]

In his integral basis theorem, Garland \cite[Theorem~5.8]{Garland}
takes as generators the divided powers of the Chevalley vectors for
all real roots. For the general affine case we refer to Mitzman
\cite[Chapter~4]{Mitzman};
see also \cite[Definitions~30--31 and Theorem~32]{Paolini}.
We recall why the divided powers of the simple generators suffice.
For \(x=e_i\) or \(f_i\) and \(y\in U_\Z\), we have
\[
 \frac{(\operatorname{ad}x)^m}{m!}(y)
 =\sum_{a+b=m}(-1)^b x^{(a)}y x^{(b)}\in U_\Z
 \qquad(m\geq0).
\]
By the Chevalley--Serre relations, \(\operatorname{ad}x\) is locally
nilpotent on the generators and hence, by the Leibniz rule, on their
products. Thus \(\exp(\pm\operatorname{ad}x)\) preserves \(U_\Z\),
as does each simple reflection representative
\(\exp(\operatorname{ad}e_i)\exp(-\operatorname{ad}f_i)\exp(\operatorname{ad}e_i)\).

For \(i\ne j\) and \(k\in\Z\), the matrix
\(t^kE_{ij}\) is a real root vector of root
\(\varepsilon_i-\varepsilon_j+k\delta\).
Each real root \(\beta\) is a Weyl translate of a simple root.
Choose \(x_\beta\) by applying a corresponding Weyl group
representative to the simple Chevalley vector. For a simple pair \(aE_{ij},a^{-1}E_{ji}\), with
\(a=1\) or \(t\), the representative of the simple reflection
has block \(\left(\begin{smallmatrix}0&a\\-a^{-1}&0\end{smallmatrix}\right)\)
on coordinates \(i,j\). Conjugation therefore preserves the set
of off-diagonal loop monomials up to sign. Their nonzero finite
root weights exclude a central term. Hence
\(x_{\varepsilon_i-\varepsilon_j+k\delta}=\pm t^kE_{ij}\).
Applying the same representative to the \(r\)th divided power of
the simple root vector gives
\[
 (t^kE_{ij})^{(r)}
 :=\frac{(t^kE_{ij})^r}{r!}\in U_\Z
 \qquad(r\geq0).
\]

Consider the cyclic shift matrix
\[
 C=C(t)=\sum_{i=1}^{n-1}E_{i,i+1}+tE_{n1}.
\]
Since \(C^n=tI_n\), the matrix \(C\) is invertible.
For \(j\in\Z\setminus n\Z\), define
\(B_j=C^j,\)
where the powers are taken in the matrix algebra
\(\operatorname{Mat}_n(\Q[t,t^{-1}])\).
Note that \(C^j\) is traceless whenever \(n\nmid j\),
whereas \(C^{kn}=t^kI_n\) for \(k\in\Z\).
Thus \(B_j\in\widehat{\mathfrak{sl}}_n'\).
We now use these elements to describe the principal
Heisenberg subalgebra of \(\widehat{\mathfrak{sl}}_n'\).

\begin{lemma}[Principal Heisenberg modes]
\label{lem:principal-bracket}
For \(j,k\in\Z\setminus n\Z\), the \(B_j\) are traceless
loops and satisfy
\[
 [B_j,B_k]_{\mathrm{aff}}=j\delta_{j,-k}c,\qquad
 B_1=\sum_{i=0}^{n-1}e_i,\qquad
 B_{-1}=\sum_{i=0}^{n-1}f_i.
\]
\end{lemma}

\begin{proof}
Since \(C\) is a cyclic shift, \(C^j\) has no diagonal
entries for \(n\nmid j\). Moreover,
\(C=\sum_i e_i\) and \(C^{-1}=\sum_i f_i\).
As the powers of \(C\) commute, the matrix commutator
vanishes. Put \(s=j+k\). Differentiating and using
cyclicity of the trace, we obtain
\[
\tr((C^j)'C^k)=j\tr(C^{s-1}C'),
\]
also for \(j<0\), since
\((C^{-1})'=-C^{-1}C'C^{-1}\).
If \(s\ne0\), this equals
\((j/s)(\tr C^s)'\), whose residue is zero.
If \(s=0\), then \(C'=E_{n1}\) gives
\(C^{-1}C'=t^{-1}E_{11}\), so the residue is \(j\).
The result follows from \eqref{eq:affine-cocycle}.
\end{proof}

\subsection{The basic module and its Fock realization}

Let \(V(\Lambda_0)\) be the irreducible level-one basic module of \(\widehat{\mathfrak{sl}}_n'\) over \(\C\) with highest-weight vector \(v=v_{\Lambda_0}\). Let 
\[
V_\Q(\Lambda_0)=U(\widehat{\mathfrak{sl}}_n')v,
 \qquad
 V_\Z(\Lambda_0)=U_\Z v.
\]
The principal grading is determined by
\[
\deg v=0,\qquad \deg h_i=0,\qquad
 \deg f_i=1,\qquad \deg e_i=-1.
\]
The homogeneous component of degree \(d\) is spanned
by the vectors
\[
 f_{i_1}\cdots f_{i_d}v,\qquad 0\leq i_1,\ldots,i_d<n,
\]
and is therefore finite dimensional. Further, the lattice duals
are taken degree by degree.

For an integrable \(\widehat{\mathfrak{sl}}_n'\)-module \(M_\Q\) with representation \(\pi_M\), an admissible
\(\Z\)-form of \(M_\Q\) is a free \(\Z\)-submodule \(M_\Z\) stable under the action
of \(U_\Z\) such that the
natural map \(\Q\otimes_\Z M_\Z\to M_\Q\) is an isomorphism.
For a commutative \(\Z\)-algebra \(R\) write \(M_R=R\otimes_\Z M_\Z\),
retaining \(\pi_M\) for the action after extension to a field containing \(\Q\).

\begin{lemma}[Admissibility of the integral basic module]\label{lem:basic-admissible}
The module \(V_\Z(\Lambda_0)\) is an admissible \(\Z\)-form of \(V_\Q(\Lambda_0)\).
\end{lemma}

\begin{proof}
By the triangular decomposition of \(U_\Z\)
\cite[Theorem~4.2]{CarboneGarland} and the
highest-weight property of \(v\), we have
\[
 V_\Z(\Lambda_0)=U_\Z v=U_\Z^-v,
\]
where \(U_\Z^-\) is generated by the divided powers
\(f_i^{(r)}\). Indeed, \(e_i^{(r)}v=0\) for \(r>0\), and
the Cartan binomials act on \(v\) by integers.
Hence \(V_\Z(\Lambda_0)\) inherits the
principal grading of \(V_\Q(\Lambda_0)\), and its
homogeneous component
\[
 V_\Z(\Lambda_0)(d)
 :=V_\Z(\Lambda_0)\cap V_\Q(\Lambda_0)(d)
\]
is spanned over \(\Z\) by the finitely many vectors
\[
 f_{i_1}^{(r_1)}\cdots f_{i_s}^{(r_s)}v,
 \qquad r_j>0,\quad \sum_{j=1}^s r_j=d.
\]
For \(d=0\), the homogeneous component is \(\Z v\).
Being a finitely generated torsion-free \(\Z\)-module,
each homogeneous component is free of finite rank.
Consequently, \(V_\Z(\Lambda_0)\) is free over \(\Z\).
It is stable under \(U_\Z\) by construction, and its
rational span is \(V_\Q(\Lambda_0)\), since \(U_\Z\)
contains the Chevalley generators.
\end{proof}

\begin{lemma}[The integral basic Shapovalov pairing]\label{lem:integral-basic-pairing}
The normalized bilinear contravariant form on \(V_\Q(\Lambda_0)\)
restricts to a symmetric \(\Z\)-valued pairing on \(V_\Z(\Lambda_0)\).
\end{lemma}

\begin{proof}
By \cite[p.~431]{BK}, the Hermitian Shapovalov form
is integral on the lattice generated by the simple
divided powers, which is precisely \(V_\Z(\Lambda_0)\)
by the preceding lemma. Its restriction to
\(V_\Q(\Lambda_0)\) is therefore symmetric and
bilinear over \(\Q\). Moreover, it satisfies
\[
 (v,v)=1,\qquad
 (e_i u,w)=(u,f_i w),
\]
for all \(u,w\in V_\Q(\Lambda_0)\).
These properties characterize the normalized
contravariant form, and the assertion follows.
\end{proof}

We extend the contravariant form bilinearly under scalar
extension. Set \(K_n=\Q(\zeta_n)\), \(O_n=\Z[\zeta_n]\), and
\(V_{K_n}=K_n\otimes_\Q V_\Q(\Lambda_0)\).
For our subsequent study of Hall--Littlewood functions,
we describe the principal realization of \(V_{K_n}\)
with an arbitrary normalization.

\begin{lemma}[Principal Fock realization]
\label{lem:cyclotomic-Fock-coordinates}
For any choice of \(\kappa_m\in K_n^\times\), where
\(m>0\) and \(n\nmid m\), there is a graded
\(K_n\)-linear isomorphism
\[
 \Phi_{\boldsymbol\kappa}:
 K_n[p_m:m>0,\ n\nmid m]\longrightarrow V_{K_n},
 \qquad \Phi_{\boldsymbol\kappa}(1)=v,
\]
where \(\deg p_m=m\). Under this isomorphism,
the principal Heisenberg modes act as
\[
 B_{-m}=\kappa_m p_m,\qquad
 B_m=\frac{m}{\kappa_m}\frac{\partial}{\partial p_m}.
\]
\end{lemma}

\begin{proof}
The principal grading on \(\widehat{\mathfrak{sl}}_n'\)
is given by
\[
 \deg(t^kE_{ij})=i-j-nk,\qquad \deg c=0.
\]
Indeed, this is compatible with the affine bracket
\eqref{eq:affine-cocycle} and agrees with the grading
of the Chevalley generators.
Since \(C\) and \(C^{-1}\) are homogeneous of degrees
\(-1\) and \(1\), respectively, \(B_j=C^j\) has degree
\(-j\). In particular, \(B_m v=0\) for \(m>0\).

By Lemma~\ref{lem:principal-bracket}, the negative
Heisenberg modes commute. Thus the map
\[
 \Phi_{\boldsymbol\kappa}(f)
 =f\bigl((\kappa_m^{-1}B_{-m})_m\bigr)v
\]
is well defined and preserves the grading. Clearly,
\[
 B_{-m}\Phi_{\boldsymbol\kappa}(f)
 =\kappa_m\Phi_{\boldsymbol\kappa}(p_m f).
\]
Since \(c\) acts as the identity, we have
\[
 [B_m,\kappa_j^{-1}B_{-j}]
 =\frac{m}{\kappa_m}\delta_{m,j}I.
\]
Together with \(B_m v=0\), this gives
\[
 B_m\Phi_{\boldsymbol\kappa}(f)
 =\frac{m}{\kappa_m}
 \Phi_{\boldsymbol\kappa}
 \left(\frac{\partial f}{\partial p_m}\right).
\]
Consequently, the kernel of \(\Phi_{\boldsymbol\kappa}\)
is stable under all partial derivatives. If the kernel
were nonzero, an element of minimal total polynomial
degree would have to be constant, contradicting
\(\Phi_{\boldsymbol\kappa}(1)=v\ne0\).
Hence \(\Phi_{\boldsymbol\kappa}\) is injective.

On the other hand, the principal character of the
basic module is
\[
 \sum_{d\geq0}\dim_{K_n}V_{K_n}(d)z^d
 =\prod_{\substack{m>0\\n\nmid m}}(1-z^m)^{-1}
\]
\cite[Table~E and Proposition~2.2, pp.~94, 96]{KKLW},
which is also the graded character of
\(K_n[p_m:m>0,\ n\nmid m]\).
It follows that \(\Phi_{\boldsymbol\kappa}\) is
surjective, completing the proof.
\end{proof}

Taking \(\kappa_m=1-\zeta_n^m\), we obtain the principal
realization of \(V_{K_n}\) in Hall--Littlewood coordinates.
To compare the corresponding integral lattices, we next
construct operators preserving the affine integral lattice
over \(O_n\).

\section{Integral principal Heisenberg exponentials}
\label{sec:gauss-factorizations}

In this section, we study the integrality of the
exponentials of the negative principal Heisenberg modes.
Let \(u\) be a formal variable independent of \(t\) and set
\[
 Z_n(u)=\sum_{\substack{m\geq1\\ n\nmid m}}
 B_{-m}\frac{u^m}{m}, \qquad
 Z_{n,a}(u)=Z_n(u)-Z_n(\zeta_n^a u)
 \qquad(1\leq a<n).
\]
Since \(C(t)^n=tI_n\), we have
\(C(t)^{-1}=t^{-1}C(t)^{n-1}
 \in\operatorname{Mat}_n(\Z[t^{-1}]).\)
Consequently, all negative powers of \(C(t)\) have entries
in \(\Z[t^{-1}]\). Moreover, \(C(t)^{-m}\) is traceless
whenever \(n\nmid m\). Hence
\[
 Z_n(u)\in\mathfrak{sl}_n(\Q[t^{-1}])[[u]],
 \qquad
 Z_{n,a}(u)\in\mathfrak{sl}_n(K_n[t^{-1}])[[u]].
\]
Let \(M_\Z\) be an admissible \(\Z\)-form of an
integrable \(\widehat{\mathfrak{sl}}_n'\)-module
\(M_\Q\). For \(\nu\in\Q\), define
\[
 \mathscr E_{M,\nu}(u)
 =\exp\!\bigl(\nu\pi_M(Z_n(u))\bigr),\qquad
 \mathscr G_{M,a}(u)
 =\exp\!\bigl(\pi_M(Z_{n,a}(u))\bigr).
\]
Since \(Z_n(u)\) and \(Z_{n,a}(u)\) have zero constant
term, both exponentials are well defined as formal
power series in \(u\). Set \(D_n=\Z[1/n]\).

\begin{theorem}[Integral cyclotomic exponentials]
\label{thm:intro-universal}
For every admissible \(\Z\)-form \(M_\Z\), the following hold.
\begin{enumerate}[label=\textup{(\roman*)},leftmargin=2.5em,
                  itemsep=2pt,topsep=3pt]
\item \(\mathscr E_{M,1}(u)M_{D_n}\subseteq M_{D_n}[[u]]\).
\item For \(1\leq a<n\), and the identity \(I\)  on the module, we have
\[\mathscr G_{M,a}(u)M_{O_n}
 \subseteq M_{O_n}[[u]],\qquad
 \bigl(\mathscr G_{M,a}(u)-I\bigr)M_{O_n}
 \subseteq(1-\zeta_n^a)M_{O_n}[[u]].
\]
\item The cyclotomic factors commute and satisfy
\[
 \prod_{a=1}^{n-1}\mathscr G_{M,a}(u)
 =\mathscr E_{M,n}(u),\qquad
 \mathscr E_{M,n}(u)M_\Z\subseteq M_\Z[[u]].
\]
\end{enumerate}
\end{theorem}

Part~\textup{(ii)} with \(a=1\) will be used in the
subsequent study of the integral basic module.
To prove the theorem, we first compute these exponentials
in the standard loop representation and then lift their
matrix factorizations to operators on \(M_\Q\).

\subsection{Matrix formulas for the exponentials}

Set \(\mathsf X=uC(t)^{-1}\) and \(\vartheta=u^nt^{-1}\), so
\(\mathsf X^n=\vartheta I_n\). Since \(C(t)^{-1}\) is a weighted cyclic shift, the only nonconstant
term in the determinant expansion of \(I_n-z\mathsf X\)
comes from the full \(n\)-cycle. Hence
\begin{equation}\label{eq:det-I-zX}
 \det(I_n-z\mathsf X)=1-z^n\vartheta.
\end{equation}
Recall that by standard level-zero representation
\(\rho_{\mathrm{std}}\), we have
\(\rho_{\mathrm{std}}(B_j)=C(t)^j.\)
Moreover, the following proposition holds.

\begin{proposition}[Matrix formulas for the principal exponentials]
\label{prop:three-matrices}
With \(\mathsf X=uC(t)^{-1}\), the following identities hold.
\begin{enumerate}[label=\textup{(\roman*)},leftmargin=2.5em,
                  itemsep=2pt,topsep=3pt]
\item In \(\operatorname{SL}_n(D_n[t^{-1}][[u]])\),
\begin{equation}\label{eq:single-matrix}
 \exp\bigl(\rho_{\mathrm{std}}Z_n(u)\bigr)
 =(I_n-\mathsf X^n)^{1/n}(I_n-\mathsf X)^{-1}.
\end{equation}

\item For \(1\leq a<n\), in
\(\operatorname{SL}_n(O_n[t^{-1}][[u]])\),
\begin{equation}\label{eq:cyclotomic-matrix}
 \exp\bigl(\rho_{\mathrm{std}}Z_{n,a}(u)\bigr)
 =(I_n-\zeta_n^a\mathsf X)(I_n-\mathsf X)^{-1}.
\end{equation}
Moreover, this matrix is congruent to \(I_n\) modulo
\(1-\zeta_n^a\).

\item The product of the matrices in \textup{(ii)} belongs to
\(\operatorname{SL}_n(\Z[t^{-1}][[u]])\) and satisfies
\begin{equation}\label{eq:product-matrix}
 \exp\bigl(n\rho_{\mathrm{std}}Z_n(u)\bigr)
 =(I_n-\mathsf X^n)(I_n-\mathsf X)^{-n}.
\end{equation}
\end{enumerate}
\end{proposition}

\begin{proof}
By the definition of \(Z_n(u)\),
\[
 \rho_{\mathrm{std}}Z_n(u)
 =-\log(I_n-\mathsf X)
 +\frac1n\log(I_n-\mathsf X^n).
\]
Exponentiating gives \eqref{eq:single-matrix}.
Write \((1-z)^{1/n}=1+\sum_{k\ge1}a_kz^k\).
In its \(n\)th power \(1-z\), the coefficient of \(z^k\) is
\(na_k\) plus an integer polynomial in \(a_1,\ldots,a_{k-1}\).
Thus induction on \(k\) gives \(a_k\in D_n=\Z[1/n]\).
Since
\((I_n-\mathsf X)^{-1}=\sum_{k\geq0}\mathsf X^k\),
the matrix has entries in \(D_n[t^{-1}][[u]]\).
Its determinant is one by \eqref{eq:det-I-zX}.
Replacing \(u\) by \(\zeta_n^a u\) leaves
\(\mathsf X^n\) unchanged, giving \eqref{eq:cyclotomic-matrix}.
Moreover,
\begin{equation}\label{eq:cyclotomic-linear-congruence}
 (I_n-\zeta_n^a\mathsf X)(I_n-\mathsf X)^{-1}-I_n
 =(1-\zeta_n^a)\mathsf X(I_n-\mathsf X)^{-1},
\end{equation}
which proves the asserted congruence.
Finally,
\[
 \prod_{a=1}^{n-1}(I_n-\zeta_n^a\mathsf X)
 =(I_n-\mathsf X^n)(I_n-\mathsf X)^{-1}.
\]
This gives \eqref{eq:product-matrix}, whose entries are
integral and whose determinant is one.
\end{proof}

\begin{remark}[The denominator in the single exponential]
\label{rem:real-denominator}
The coefficient of \(u^n\) in
\eqref{eq:single-matrix} is
\[
 \frac{n-1}{n}t^{-1}I_n.
\]
Since \(O_n\cap\Q=\Z\), this coefficient does not belong
to \(O_n[t^{-1}]\). Thus the single exponential does not
preserve the standard \(O_n\)-lattice.
\end{remark}

\subsection{Lifting Gauss factorizations}

Let \(R\in\{\Z,D_n,O_n\}\), let \(F=\operatorname{Frac}(R)\),
and set \(A_S=S[t^{-1}][[u]]\) for \(S=R,F\).
For an admissible \(\Z\)-form \(M_\Z\), write
\[
 M_R=R\otimes_\Z M_\Z,\qquad
 M_F=F\otimes_R M_R.
\]
On the nonpositive current algebra
\(\mathfrak{sl}_n(F[t^{-1}])\), the affine cocycle
vanishes. Indeed, for \(A,D\in\mathfrak{sl}_n(F)\)
and \(r,s\geq0\),
\[
 \omega(At^{-r},Dt^{-s})
 =-r\tr(AD)\operatorname{Res}_{t=0}t^{-r-s-1}\,dt=0,
\]
since the residue can be nonzero only when \(r=s=0\),
in which case \(r=0\). Thus the affine bracket reduces
to the ordinary matrix commutator. The standard
level-zero representation, extended to \(F\), is
faithful on this subalgebra.

For distinct \(i,j\in\{1,\ldots,n\}\) and
\(b=\sum_{r\geq0}b_r(u)t^{-r}\in A_F\), define
\[
 \mathsf x_{ij,M}(b)
 =\exp\bigl(\pi_M(E_{ij}b)\bigr)
 =\prod_{r\geq0}\sum_{k\geq0}b_r(u)^k
 \pi_M\bigl((E_{ij}t^{-r})^{(k)}\bigr).
\]
The parameters arising in the Gauss factorizations below
need not vanish at \(u=0\). Nevertheless, this product
is well defined on \(M_F\). Indeed, modulo \(u^{D+1}\),
only finitely many modes \(E_{ij}t^{-r}\) occur, since
each coefficient of \(b\) is a polynomial in \(t^{-1}\).
For each fixed \(v\in M_F\), integrability gives
\[
 \pi_M(E_{ij}t^{-r})^{N_r}v=0
\]
for some \(N_r\). These modes commute, so only finitely
many terms contribute in each \(u\)-degree.

If \(b\in A_R\), the divided powers in the above expansion
preserve \(M_\Z\), since \(E_{ij}t^{-r}\) is, up to sign,
a real-root vector. Hence
\[
 \mathsf x_{ij,M}(b)M_R
 \subseteq M_R[[u]].
\]
Moreover, if \(b,\widetilde b\in A_R\) satisfy
\(b\equiv\widetilde b\pmod{JA_R}\), then
\[
 \bigl(\mathsf x_{ij,M}(b)
 -\mathsf x_{ij,M}(\widetilde b)\bigr)M_R
 \subseteq JM_R[[u]]
\]
for every ideal \(J\subseteq R\). Finally, the commutativity
of the divided powers gives
\[
 \mathsf x_{ij,M}(b)\mathsf x_{ij,M}(\widetilde b)
 =\mathsf x_{ij,M}(b+\widetilde b).
\]

Now let \(E_{i_\nu j_\nu}\), \(1\leq\nu\leq s\),
be a finite sequence of matrix units, with
\(i_\nu\ne j_\nu\), and let \(b_\nu\in A_F\).
Write
\[
 P_{\mathrm{std}}
 =\prod_{\nu=1}^s
 (I_n+b_\nu E_{i_\nu j_\nu}),\qquad
 P_M=\prod_{\nu=1}^s
 \mathsf x_{i_\nu j_\nu,M}(b_\nu),
\]
where both products are taken in increasing order
from left to right. A prime denotes formal differentiation
with respect to \(u\).

\begin{lemma}[Logarithmic derivatives of root operators]
\label{lem:coefficientwise-root-word}
Let \(Z\in\mathfrak{sl}_n(F[t^{-1}])[[u]]\),
\(b\in A_F\), and \(x=\mathsf x_{ij,M}(b)\). Then
\begin{align}
 x'x^{-1}&=\pi_M(E_{ij}b'),\label{eq:root-log-derivative}\\
 x\pi_M(Z)x^{-1}
 &=\pi_M\bigl(\exp(\operatorname{ad}(E_{ij}b))Z\bigr).
 \label{eq:root-adjoint}
\end{align}
For the products \(P_{\mathrm{std}}\) and \(P_M\)
defined above, there is a unique
\(\Omega_P\in\mathfrak{sl}_n(F[t^{-1}])[[u]]\)
such that
\[
 P_M'P_M^{-1}=\pi_M(\Omega_P),\qquad
 P_{\mathrm{std}}'P_{\mathrm{std}}^{-1}
 =\rho_{\mathrm{std}}(\Omega_P).
\]
\end{lemma}

\begin{proof}
Set \(Y=E_{ij}b\) and \(X=\pi_M(Y)\).
All calculations are understood coefficientwise, justified
by the local finiteness established above.
Since the affine cocycle vanishes and \([Y,Y']=0\),
we have \([X,X']=0\), whence
\[
 x'x^{-1}=X'=\pi_M(E_{ij}b').
\]
Moreover, the vanishing of the cocycle identifies
operator commutators with matrix commutators.
Since \(Y^2=0\), we have \((\operatorname{ad}Y)^3=0\).
Consequently,
\[
 x\pi_M(Z)x^{-1}
 =\sum_{k=0}^{2}\frac{1}{k!}
   \pi_M\bigl((\operatorname{ad}Y)^kZ\bigr),
\]
which proves \eqref{eq:root-adjoint}.

Now write
\[
 g_\nu=I_n+b_\nu E_{i_\nu j_\nu},
 \qquad
 x_\nu=\mathsf x_{i_\nu j_\nu,M}(b_\nu).
\]
By the product rule,
\[
 P_M'P_M^{-1}
 =\sum_{\nu=1}^s
 \operatorname{Ad}(x_1\cdots x_{\nu-1})
 (x_\nu'x_\nu^{-1}).
\]
Using the two identities above, we obtain
\(P_M'P_M^{-1}=\pi_M(\Omega_P),\)
where
\[
 \Omega_P=
 \sum_{\nu=1}^s
 \operatorname{Ad}(g_1\cdots g_{\nu-1})
 (E_{i_\nu j_\nu}b_\nu').
\]
The same product-rule computation in the standard
representation gives
\(P_{\mathrm{std}}'P_{\mathrm{std}}^{-1}
 =\rho_{\mathrm{std}}(\Omega_P).\)
Finally, uniqueness follows from the faithfulness of
\(\rho_{\mathrm{std}}\) on the nonpositive current algebra.
\end{proof}

To lift the diagonal factors, for \(1\leq i<n\) and \(s\in1+uA_R\) set
\[
 \mathsf w_{i,M}(s)=
 \mathsf x_{i,i+1,M}(s)\mathsf x_{i+1,i,M}(-s^{-1})
 \mathsf x_{i,i+1,M}(s),\qquad
 \mathsf d_{i,M}(s)=\mathsf w_{i,M}(s)\mathsf w_{i,M}(1)^{-1}.
\]
The corresponding three elementary matrices multiply on
the \(i,i+1\) block to
\(\bigl(\begin{smallmatrix}0&s\\-s^{-1}&0\end{smallmatrix}\bigr)\).
Thus \(\mathsf d_{i,M}(s)\) lifts the diagonal matrix \(\mathsf h_i(s)\)
with entries \(s,s^{-1}\) in positions \(i,i+1\) and \(1\) elsewhere.
If \(s\equiv1\bmod JA_R\), then \(s^{-1}\equiv1\bmod JA_R\) as well,
so \(\mathsf w_{i,M}(s)\equiv\mathsf w_{i,M}(1)\) and
\(\mathsf d_{i,M}(s)\equiv I\) modulo \(J\) on \(M_R\). The elementary and diagonal operators therefore provide
a lift of the Gauss decomposition to \(M_R\), preserving
the integral lattice and the corresponding congruences.

\begin{proposition}[Lifting Gauss decompositions]
\label{prop:integral-Gauss-lift}
Let \(J\) be an ideal of \(R\) and set
\(A=R[t^{-1}][[u]]\). Every \(g\in\operatorname{SL}_n(A)\)
with \(g(0)=I_n\) admits a factorization into elementary
matrices over \(A\). Replacing these factors by the
corresponding real-root operators gives a lift
\(\mathsf g_M\) preserving \(M_R[[u]]\).
Moreover, if \(g\equiv I_n\pmod{JA}\), then
\(\mathsf g_M\equiv I\pmod J\) on \(M_R\).
\end{proposition}

\begin{proof}
Since \(g(0)=I_n\), the first pivot \(a\) belongs to
\(1+uA\). Using the block decomposition
\[
 \begin{pmatrix}a&b\\c&H\end{pmatrix}
 =
 \begin{pmatrix}1&0\\ca^{-1}&I\end{pmatrix}
 \begin{pmatrix}a&0\\0&H-ca^{-1}b\end{pmatrix}
 \begin{pmatrix}1&a^{-1}b\\0&I\end{pmatrix},
\]
and noting that \(H-ca^{-1}b\) has constant term \(I\),
we obtain by iteration a Gauss decomposition \(g=LDU\),
where \(L\) and \(U\) are lower and upper unitriangular,
respectively, and
\(D=\operatorname{diag}(d_1,\ldots,d_n)\) with
\(d_i\in1+uA\). Moreover, \(L(0)=U(0)=I_n\).
Since reduction modulo \(JA\) commutes with inversion
of units, \(g\equiv I_n\) implies \(L,D,U\equiv I_n\)
modulo \(JA\).

Factor \(L\) into elementary matrices
\(I_n+L_{ij}E_{ij}\), \(i>j\), in increasing row order
and then increasing column order. Similarly, factor
\(U\) into \(I_n+U_{ij}E_{ij}\), \(i<j\), in decreasing
column order and then increasing row order.
In either product, \(E_{ij}E_{k\ell}=0\) whenever
\(E_{ij}\) precedes \(E_{k\ell}\), so the products
recover \(L\) and \(U\), respectively.
Setting \(s_i=d_1\cdots d_i\), we have
\[
 D=\prod_{i=1}^{n-1}\mathsf h_i(s_i),
\]
since \(\prod_i d_i=1\).

Replacing the elementary factors by \(\mathsf x_{ij,M}\)
and the diagonal factors by \(\mathsf d_{i,M}(s_i)\),
in the prescribed order, gives the lift \(\mathsf g_M\).
Each factor preserves \(M_R[[u]]\).
If \(g\equiv I_n\pmod{JA}\), then the off-diagonal
parameters belong to \(JA\) and \(s_i\equiv1\pmod{JA}\).
The assertion follows from the congruence properties
of \(\mathsf x_{ij,M}\) and \(\mathsf d_{i,M}\).
\end{proof}

It remains to identify the lifted operators with the
corresponding exponentials. This is achieved by comparing
their right logarithmic derivatives and their values at
\(u=0\).

\begin{corollary}[Compatibility with commuting exponentials]
\label{cor:exponential-Gauss-lift}
Let \(\mathsf g_M(u)\) be the lift of \(g(u)\) constructed in
Proposition~\ref{prop:integral-Gauss-lift}. Suppose that
\[
 g(u)=\exp\bigl(\rho_{\mathrm{std}}Y(u)\bigr),
 \qquad
 Y(u)\in u\mathfrak{sl}_n(F[t^{-1}])[[u]],
\]
where the coefficients of \(Y(u)\) commute. Then
\(\mathsf g_M(u)=\exp(\pi_M Y(u))\)
on \(M_F\).
\end{corollary}

\begin{proof}
Expressing the diagonal factors in terms of root operators,
we obtain from Lemma~\ref{lem:coefficientwise-root-word}
\[
 \mathsf g_M'\mathsf g_M^{-1}=\pi_M(\Omega),
 \qquad
 g'g^{-1}=\rho_{\mathrm{std}}(\Omega)
\]
for some \(\Omega\in\mathfrak{sl}_n(F[t^{-1}])[[u]]\).
Since the coefficients of \(Y\) commute,
we have \(g'g^{-1}=\rho_{\mathrm{std}}(Y')\).
By the faithfulness of \(\rho_{\mathrm{std}}\) on the
nonpositive current algebra, we have \(\Omega=Y'\).
As the affine cocycle vanishes on this subalgebra,
the coefficients of \(\pi_M Y\) also commute. Hence
\[
 \mathsf g_M'\mathsf g_M^{-1}
 =\pi_M(Y')
 =\bigl(\exp(\pi_M Y)\bigr)'\exp(-\pi_M Y).
\]
It follows that
\[
 \frac{d}{du}\bigl(\exp(-\pi_M Y)\mathsf g_M\bigr)=0.
\]
Since \(L(0)=U(0)=I_n\) and \(\mathsf d_{i,M}(1)=I\),
we have \(\mathsf g_M(0)=I\). Together with \(Y(0)=0\)
and \(\operatorname{char}F=0\), this gives
\(\exp(-\pi_M Y)\mathsf g_M=I\), as desired.
\end{proof}

\begin{proof}[Proof of Theorem~\ref{thm:intro-universal}]
By Lemma~\ref{lem:principal-bracket}, the coefficients of
all the exponents commute. Applying
Proposition~\ref{prop:integral-Gauss-lift} and
Corollary~\ref{cor:exponential-Gauss-lift} to the three
matrices in Proposition~\ref{prop:three-matrices}
over \(D_n\), \(O_n\), and \(\Z\), respectively, gives
the required integrality, while
\eqref{eq:cyclotomic-linear-congruence} gives the
congruence in \textup{(ii)}.
Since \(\sum_{a=1}^{n-1}(1-\zeta_n^{am})=n\) for
\(n\nmid m\), we have \(\sum_{a=1}^{n-1}Z_{n,a}=nZ_n\).
By commutativity of the negative modes,
\(\prod_{a=1}^{n-1}\mathscr G_{M,a}=\mathscr E_{M,n}\) is obtained.
\end{proof}

\section{The localized Hall--Littlewood lattice}
\label{sec:localized-lattice}

In the principal realization, Theorem~\ref{thm:intro-universal}\textup{(ii)}
gives multiplication operators that preserve the affine lattice over
\(O_n\).  To identify the lattice after inverting \(n\), we first
determine the basis dual to the regular \(Q\)-functions for the
contravariant form.  For \(a=1\), the nonconstant coefficients of
the cyclotomic exponential, divided by \(1-\zeta_n\), will act by
multiplication by the one-row elements of this dual basis.

\subsection{The two pairings and the dual Hall--Littlewood bases}

Throughout this section, we write
\(P_\lambda=P_\lambda(X;\zeta_n)\) and
\(Q_\lambda=Q_\lambda(X;\zeta_n)\)
for the specialized Hall--Littlewood functions,
suppressing the alphabet \(X\) and the parameter
\(\zeta_n\) from the notation.
Let \(c_m=1-\zeta_n^m\) for \(m\geq1\) with \(n\nmid m\).
By Lemma~\ref{lem:cyclotomic-Fock-coordinates}, we identify
the basic module with \(V_{K_n}=K_n[p_m:m\geq1,\ n\nmid m]\),
with vacuum \(1\) and Heisenberg operators
\begin{equation}\label{eq:general-Fock-normalization}
 B_{-m}=c_m p_m,\qquad
 B_m=\frac{m}{c_m}\frac{\partial}{\partial p_m}
 \qquad(m\geq1,\ n\nmid m).
\end{equation}

Let \(\CReg_n(d)\) denote the set of partitions of \(d\)
with no part divisible by \(n\), and \(\Reg_n(d)\) the
set of partitions of \(d\) with each part occurring
fewer than \(n\) times. Write \(\CReg_n\) and \(\Reg_n\)
for their respective unions over all \(d\).
For a partition \(\rho\), let \(m_j(\rho)\) be the
multiplicity of \(j\), \(\ell(\rho)\) its length, and 
\(z_\rho=\prod_{j\geq1}j^{m_j(\rho)}m_j(\rho)!\).
For \(\rho\in\CReg_n\), set
\(p_\rho=\prod_i p_{\rho_i}\) and
\(c_\rho=\prod_i c_{\rho_i}\).

The power sums \(p_\rho\), \(\rho\in\CReg_n\), and the
regular Hall--Littlewood functions \(P_\lambda\),
\(\lambda\in\Reg_n\), form two bases of \(V_{K_n}\)
\cite[Chapter~III, \S7, Example~7]{Macdonald}.
In the relation \(Q_\lambda=b_\lambda(\zeta_n)P_\lambda\),
the factor
\[
 b_\lambda(\zeta_n)=
 \prod_{i\geq1}\prod_{j=1}^{m_i(\lambda)}(1-\zeta_n^j)
\]
is nonzero precisely when \(\lambda\in\Reg_n\).
Thus the regular \(Q_\lambda\) form another basis,
while the nonregular \(Q_\lambda\) vanish.
Set \(O_n^\circ=O_n[1/n]\) and write
\[
 \mathcal B_n^\circ
 =\bigoplus_{\lambda\in\Reg_n}O_n^\circ P_\lambda
\]
for the localized \(P\)-lattice.

Recall that the normalized bilinear contravariant form
on \(V_{\Q}(\Lambda_0)\) was introduced in
Lemma~\ref{lem:integral-basic-pairing} and extended to
\(V_{K_n}\). We now introduce the specialized Hall
pairing on \(V_{K_n}\). In the power-sum basis, these
two pairings are given by
\begin{equation}\label{eq:reduced-pairings}
 \langle p_\rho,p_\sigma\rangle_{\zeta_n}
 =\delta_{\rho,\sigma}\frac{z_\rho}{c_\rho},\qquad
 (p_\rho,p_\sigma)
 =\delta_{\rho,\sigma}\frac{z_\rho}{c_\rho^2}.
\end{equation}
Indeed, the Chevalley anti-involution acts on the current
algebra by transposition and \(t\mapsto t^{-1}\).
Since \(C(t^{-1})^{\mathsf T}=C(t)^{-1}\), it interchanges
\(B_{-m}\) and \(B_m\). By
\eqref{eq:general-Fock-normalization}, multiplication by
\(p_m\) is adjoint to
\[
 \frac{m}{c_m^2}\frac{\partial}{\partial p_m}.
\]
Repeated application of this adjoint relation, together
with \((1,1)=1\), gives the second formula in
\eqref{eq:reduced-pairings}.

Let \(\tau\) be the \(K_n\)-algebra automorphism of
\(V_{K_n}\) defined by
\[
 \tau(p_m)=c_m p_m
 \qquad(m\geq1,\ n\nmid m).
\]
Since \(\tau(p_\rho)=c_\rho p_\rho\), it follows from
\eqref{eq:reduced-pairings} that
\begin{equation}\label{eq:tau-pairing}
 (\tau F,G)=\langle F,G\rangle_{\zeta_n}
 \qquad(F,G\in V_{K_n}).
\end{equation}
Thus the contravariant dual basis of the regular
\(Q\)-functions is obtained by applying \(\tau\) to
their Hall dual basis.

Define the regular \(Q\)-lattice by
\[
 \LL_{n,O}:=
 \bigoplus_{\lambda\in\Reg_n}O_n Q_\lambda,
 \qquad
 \LL_n^\circ:=
 O_n^\circ\otimes_{O_n}\LL_{n,O}.
\]
For a graded lattice \(L=\bigoplus_{d\geq0}L(d)\),
its dual with respect to the contravariant form is
defined degree by degree by
\[
 L^\#:=\bigoplus_{d\geq0}L(d)^\#,
 \qquad
 L(d)^\#:=
 \left\{
 v\in V_{K_n}(d):
 (v,w)\in S\text{ for all }w\in L(d)
 \right\},
\]
where \(S\) is the coefficient ring of \(L\), and
\(V_{K_n}(d)\) denotes the degree-\(d\) component
of \(V_{K_n}\).

\begin{lemma}[The dual Hall--Littlewood bases]\label{lem:localized-reduced-dual}
For \(\lambda,\mu\in\Reg_n\), one has
\((R_\lambda^{(n)},Q_\mu)=\delta_{\lambda,\mu}\).  Consequently
\[
 \LL_{n,O}^{\#}=\bigoplus_{\lambda\in\Reg_n}O_n R_\lambda^{(n)},
 \qquad
 (\LL_n^\circ)^{\#}=\tau(\mathcal B_n^\circ).
\]
\end{lemma}

\begin{proof}
Specializing the Hall--Littlewood Cauchy identity
\cite[Chapter~III, (4.4)]{Macdonald} at \(\zeta_n\) gives
\[
 \sum_{\lambda\in\Reg_n}P_\lambda(X)Q_\lambda(Y)
 =
 \sum_{\rho\in\CReg_n}
 \frac{c_\rho}{z_\rho}p_\rho(X)p_\rho(Y).
\]
Pairing in the \(X\)-variables with \(Q_\mu(X)\) under
the Hall pairing and using~\eqref{eq:reduced-pairings},
we obtain
\[
 \sum_{\lambda\in\Reg_n}
 \langle P_\lambda,Q_\mu\rangle_{\zeta_n}Q_\lambda(Y)
 =Q_\mu(Y).
\]
Since the regular \(Q_\lambda\) form a basis, this gives
\(\langle P_\lambda,Q_\mu\rangle_{\zeta_n}
 =\delta_{\lambda,\mu}.\)
Now \(R_\lambda^{(n)}=\tau P_\lambda\), so
\eqref{eq:tau-pairing} yields
\((R_\lambda^{(n)},Q_\mu)=\delta_{\lambda,\mu}.\)
Consequently, pairing a vector
\(F=\sum_\lambda a_\lambda R_\lambda^{(n)}\)
with \(Q_\mu\) recovers its coefficient \(a_\mu\).
The asserted dual lattice descriptions follow.
\end{proof}

\subsection{One-row operators and localization}

To compare the two lattices we use multiplication by one-row
functions. For \(r\geq1\) write \(P_r=P_{(r)}\),
\(q_r=Q_{(r)}=(1-\zeta_n)P_r\), and \(R_r^{(n)}=\tau P_r\).
With \(q_0=1\), the one-row formula \cite[Chapter~III, (2.10)]{Macdonald}
reads
\[
 q(u)=\sum_{r\geq0}q_ru^r
 =\exp\left(\sum_{\substack{m\geq1\\n\nmid m}}
                      c_m p_m\frac{u^m}{m}\right).
\]
Over \(O_n\), the span of the regular \(Q_\lambda\) is the algebra
\(O_n[q_1,q_2,\ldots]\) \cite[\S2, after Lemma~2.1]{Totaro}.
After inverting \(n\) we may use the \(P_r\) as generators as well.
Indeed, for
\(1\leq j<n\), let \(h\) be the order of \(\zeta_n^j\).
Then
\[
 \prod_{k=1}^{h-1}(1-\zeta_n^{jk})=h.
\]
Since \(h\mid n\), the integer \(h\) is a unit in
\(O_n^\circ=O_n[1/n]\). Hence every factor
\(1-\zeta_n^j\) is a unit in \(O_n^\circ\).
As \(m_i(\lambda)<n\) for every regular partition,
\(b_\lambda(\zeta_n)\) is therefore a unit.
In particular, \(1-\zeta_n\) is a unit, so the one-row
relation \(q_r=(1-\zeta_n)P_r\) allows us to use the
\(P_r\) as generators as well. Consequently,
\begin{equation}\label{eq:localized-generators}
 \mathcal B_n^\circ=\LL_n^\circ
 =O_n^\circ[q_1,q_2,\ldots]
 =O_n^\circ[P_1,P_2,\ldots].
\end{equation}

Under the principal realization, write
\[
 \KK_{n,O}:=
 O_n\otimes_{\Z}V_\Z(\Lambda_0)
 \subset V_{K_n},
 \quad
 \KK_n^\circ:=O_n^\circ\otimes_{O_n}\KK_{n,O}.
\]
 On the basic module, write \(\mathscr G_{V,1}\) for
\(\mathscr G_{M,1}\) with \(M=V(\Lambda_0)\).
By~\eqref{eq:general-Fock-normalization}, this series
acts by multiplication by
\begin{equation}\label{eq:one-row-action}
 \exp\left(
 \sum_{\substack{m\geq1\\n\nmid m}}
 c_m^2p_m\frac{u^m}{m}\right)
 =\tau(q(u))
 =1+(1-\zeta_n)\sum_{r\geq1}R_r^{(n)}u^r.
\end{equation}
By Lemma~\ref{lem:basic-admissible},
\(V_\Z(\Lambda_0)\) is an admissible \(\Z\)-form.
Hence Theorem~\ref{thm:intro-universal}\textup{(ii)}
implies that every coefficient of
\[
 \frac{\mathscr G_{V,1}(u)-I}{1-\zeta_n}
\]
preserves the corresponding \(O_n\)-lattice
\(\mathcal K_{n,O}\). Comparing coefficients in
\eqref{eq:one-row-action}, we conclude that multiplication
by each \(R_r^{(n)}\) preserves \(\mathcal K_{n,O}\).

\begin{lemma}[Invariance under the Fock automorphism]
\label{lem:localized-one-row-tau}
One has
\(\tau(\mathcal B_n^\circ)
                         =\mathcal B_n^\circ.\)
\end{lemma}

\begin{proof}
By the one-row formula,
\begin{equation}\label{eq:tau-q-quotient}
                  \tau(q(u))=\frac{q(u)}{q(\zeta_n u)}.
\end{equation}
Indeed, the logarithm of the right-hand side is
\[
 \sum_{\substack{m\geq1\\n\nmid m}}
 \frac{c_m(1-\zeta_n^m)p_m}{m}u^m
 =
 \sum_{\substack{m\geq1\\n\nmid m}}
 \frac{c_m^2p_m}{m}u^m,
\]
which is the logarithm of the left-hand side.
Since \(q(\zeta_n u)\) has constant term one, the
quotient has coefficients in
\(O_n^\circ[q_1,q_2,\ldots]=\mathcal B_n^\circ\).
As the \(q_r\) generate this algebra by
\eqref{eq:localized-generators}, we obtain
\(\tau(\mathcal B_n^\circ)\subseteq\mathcal B_n^\circ.\)

In each degree \(d\), this inclusion gives a matrix
over \(O_n^\circ\) in the regular \(P\)-basis.
Since \(\tau(p_\rho)=c_\rho p_\rho\), its determinant is
\[
                 \prod_{\rho\in\CReg_n(d)}c_\rho.
\]
Every \(c_m\) is a unit in \(O_n^\circ\), as shown above.
Thus this determinant is a unit, and the matrix is
invertible over \(O_n^\circ\). Hence the inclusion is
an equality in every degree, proving the lemma.
\end{proof}

\begin{proof}[Proof of Theorem~\ref{thm:intro-localized-lattice}]
By Lemmas~\ref{lem:localized-reduced-dual} and
\ref{lem:localized-one-row-tau}, together with
\eqref{eq:localized-generators}, we have
\[
 (\LL_n^\circ)^\#
 =\tau(\mathcal B_n^\circ)
 =\mathcal B_n^\circ
 =\LL_n^\circ.
\]
Moreover, applying \(\tau\) to the generators in
\eqref{eq:localized-generators} gives
\(\tau(\mathcal B_n^\circ)
 =O_n^\circ[R_1^{(n)},R_2^{(n)},\ldots].\)
By~\eqref{eq:one-row-action}, multiplication by
\(R_r^{(n)}\) is the coefficient of \(u^r\) in
\((\mathscr G_{V,1}(u)-I)/(1-\zeta_n)\).
Theorem~\ref{thm:intro-universal}\textup{(ii)} therefore
shows that every \(R_r^{(n)}\) preserves
\(\KK_n^\circ\). Since the vacuum \(1\) belongs to
\(\KK_n^\circ\), we obtain
\(\LL_n^\circ\subseteq\KK_n^\circ.\)

By Lemma~\ref{lem:integral-basic-pairing}, after
scalar extension the pairing is integral on
\(\KK_n^\circ\). Hence
\(\KK_n^\circ\subseteq(\KK_n^\circ)^\#.\)
Together with the preceding inclusion and the
reversal of inclusions under duality, this gives
\[
 \LL_n^\circ\subseteq\KK_n^\circ
 \subseteq(\KK_n^\circ)^\#
 \subseteq(\LL_n^\circ)^\#
 =\LL_n^\circ.
\]
Thus all inclusions are equalities. Finally,
Lemma~\ref{lem:localized-reduced-dual} implies the asserted basis.
\end{proof}

\begin{corollary}\label{cor:intro-localized-stability}
For every affine real root \(\beta\), every \(\eta\in\mathfrak h_\Z\),
and every integer \(r\geq0\), one has
\[
 x_\beta^{(r)}\LL_n^\circ\subseteq\LL_n^\circ,\qquad
 \binom{\eta}{r}\LL_n^\circ\subseteq\LL_n^\circ.
\]
\end{corollary}

\begin{proof}
By Section~\ref{sec:principal-normalization} and
\eqref{eq:Cartan-binomial-closure}, both
\(x_\beta^{(r)}\) and \(\binom{\eta}{r}\) belong to
\(U_\Z(\widehat{\mathfrak{sl}}_n')\).
Since \(V_\Z(\Lambda_0)\) is \(U_\Z\)-stable, their
actions preserve \(\KK_n^\circ\) after scalar extension.
Theorem~\ref{thm:intro-localized-lattice} identifies
\(\KK_n^\circ=\LL_n^\circ\), proving the assertion.
\end{proof}

\subsection{The Gram determinant and the necessity of localization}

For each \(d\geq0\), let \(G_Q(d)\) denote the Gram
matrix of the contravariant form in the basis
\(\{Q_\lambda:\lambda\in\Reg_n(d)\}\).
We compute its determinant by comparing the two
pairings in~\eqref{eq:reduced-pairings}.

Write
\[
 Q_\lambda=\sum_{\rho\in\CReg_n(d)}
 M_{\rho\lambda}p_\rho,
\]
and let \(D_1,D_2\) be the diagonal matrices with
entries \(z_\rho/c_\rho\) and \(z_\rho/c_\rho^2\),
respectively. Since
\(Q_\lambda=b_\lambda(\zeta_n)P_\lambda\),
the Hall duality established in
Lemma~\ref{lem:localized-reduced-dual} gives
\[
 M^{\mathsf T}D_1M
 =\operatorname{diag}
 \bigl(b_\lambda(\zeta_n)\bigr)_{\lambda\in\Reg_n(d)},
 \qquad
 M^{\mathsf T}D_2M=G_Q(d).
\]
Here \(M\) is the transition matrix between two
bases of the degree-\(d\) component, so it is invertible
over \(K_n\). Taking determinants and eliminating
\((\det M)^2\), we obtain
\begin{equation}\label{eq:regular-Gram-ratio}
 \det G_Q(d)
 =\frac{\displaystyle\prod_{\lambda\in\Reg_n(d)}
 b_\lambda(\zeta_n)}
 {\displaystyle\prod_{\rho\in\CReg_n(d)}c_\rho}.
\end{equation}

Bessenrodt, Olsson and Stanley evaluate the reciprocal
of the ratio in~\eqref{eq:regular-Gram-ratio}
\cite[Theorem~5, p.~167]{BOS}.
In their notation, with \(r=n\), we have
\[
 A_C=\prod_{\rho\in\CReg_n(d)}c_\rho^{-1},
 \qquad
 B_R=\prod_{\lambda\in\Reg_n(d)}
 b_\lambda(\zeta_n)^{-1}.
\]
Their theorem gives
\(\frac{B_R}{A_C}=n^{d_C},\)
where \(d_C\) is the sum of the defects of the
class-regular partitions of \(d\). In our notation,
this is precisely
\[
 \delta_n(d)=
 \sum_{\rho\in\CReg_n(d)}
 \sum_{i,k\geq1}
 \left\lfloor\frac{m_i(\rho)}{n^k}\right\rfloor.
\]
Since \(B_R/A_C=(\det G_Q(d))^{-1}\), we obtain
\begin{equation}\label{eq:all-degree-Gram}
 \det G_Q(d)=n^{-\delta_n(d)}.
\end{equation}
For \(d=0\), the empty partition has defect zero,
and the formula gives determinant one, as required
by the normalization of the vacuum.

\begin{proposition}
\label{prop:first-unlocalized-determinant}
In principal degree \(n\), the regular \(Q\)-basis has Gram determinant
\[
                         \det G_Q(n)=\frac1n.
\]
\end{proposition}

\begin{proof}
For a partition \(\rho\) of \(n\), a nonzero summand
in \(\delta_n(n)\) requires \(m_i(\rho)\geq n^k\).
Since \(i n^k\leq n\), this forces \(i=k=1\)
and \(\rho=(1^n)\). This partition contributes one
to the sum, so \(\delta_n(n)=1\). The assertion
now follows from~\eqref{eq:all-degree-Gram}.
\end{proof}

The degree-\(n\) calculation shows that inverting
\(n\) is necessary in Theorem~\ref{thm:intro-localized-lattice}.
Indeed, let \(S\subseteq K_n\) be a localization of
\(O_n\), and suppose that the two lattices agree
after extension to \(S\). By
Lemma~\ref{lem:integral-basic-pairing}, their common
lattice has an \(S\)-valued contravariant form.
Since the regular \(Q\)-basis is an \(S\)-basis of
this lattice, all entries of \(G_Q(n)\), and hence
its determinant \(1/n\), must belong to \(S\).

Conversely, if \(1/n\in S\), then
\(O_n^\circ=O_n[1/n]\subseteq S\), and the equality
follows from Theorem~\ref{thm:intro-localized-lattice}
by extension of scalars. Thus inverting \(n\) is
both necessary and sufficient. In particular,
since \(O_n\cap\mathbb Q=\mathbb Z\), we have
\(1/n\notin O_n\), so the regular \(Q\)-lattice
is not integral for the contravariant form over \(O_n\).

\section{The Hall--Littlewood lattice at prime order}
\label{sec:prime-HL}

Let \(n=p\) be prime.  Over \(O_p=\Z[\zeta_p]\), the scalar
\(1-\zeta_p\) relating \(Q_{(r)}\) to \(P_{(r)}\) for \(r>0\) is no
longer invertible: its norm is \(\prod_{j=1}^{p-1}(1-\zeta_p^j)=p\). It does not allow us to pass between these two generators. Therefore, we use the Pieri rule to establish one-row
generation of the regular \(P\)-lattice over \(O_p\).
This gives an inclusion of the dual Hall--Littlewood
lattice into the affine lattice. We then compare their
discriminants degree by degree to prove equality.

\subsection{One-row generation and the dual lattice}

For \(1\leq j<p\), the quantum integer
\[
 [j]_{\zeta_p}=\frac{1-\zeta_p^j}{1-\zeta_p}
\]
is a unit in \(O_p\). Indeed, if \(1\leq s<p\) satisfies
\(js\equiv1\pmod p\), then
\[
 [j]_{\zeta_p}^{-1}
 =1+\zeta_p^j+\cdots+\zeta_p^{j(s-1)}.
\]
In particular, \([m_r(\lambda)]_{\zeta_p}\) is a unit
whenever \(\lambda\) is \(p\)-regular and \(r\) is a part of \(\lambda\); this is the
coefficient that will allow us to recover \(P_\lambda\)
from the Pieri rule.

Write \(P_\lambda=P_\lambda(X;\zeta_p)\) and
\(P_r=P_{(r)}\) for \(r\geq1\). The regular \(P\)-lattice
\[
 \mathcal B_p=\bigoplus_{\lambda\in\Reg_p}O_pP_\lambda
\]
is an \(O_p\)-subalgebra of the symmetric functions
\cite[Chapter~III, \S7, Example~7]{Macdonald};
see also \cite[\S2, definition of \(B(e)\)]{Totaro}.

\begin{lemma}[One-row generation of the regular \(P\)-lattice]
\label{lem:prime-one-row-generation}
\[
                  \mathcal B_p=O_p[P_1,P_2,\ldots].
\]
\end{lemma}

\begin{proof}
Since every one-row function belongs to \(\mathcal B_p\),
it suffices to show that every regular \(P_\lambda\)
belongs to \(O_p[P_1,P_2,\ldots]\).
We argue by induction on \(d=|\lambda|\), starting with
\(P_\varnothing=1\). Within each degree, we use a linear
ordering compatible with dominance, with larger partitions
preceding smaller ones.

Choose a smallest part \(r\) of \(\lambda\), and let
\(\mu=\lambda\setminus\{r\}\). Then \(\mu\) is again
\(p\)-regular, and \(P_\mu\) has already been generated
by induction on degree.
By the Pieri rule
\cite[Chapter~III, (3.10)]{Macdonald},
\[
 P_\mu P_r
 =\sum_{\nu:\,\nu/\mu\text{ is a horizontal }r\text{-strip}}
       f_{\mu,(r)}^{\nu}(\zeta_p)P_\nu.
\]
Every partition \(\nu\) occurring in this sum dominates
\(\lambda\). Indeed, for \(k\leq\ell(\mu)\), the first
\(k\) parts of \(\nu\) have sum at least that of \(\mu\),
which equals the sum of the first \(k\) parts of
\(\lambda\). For \(k\geq\ell(\mu)+1\), both \(\nu\)
and \(\lambda\) have at most \(\ell(\mu)+1\) parts,
so both partial sums equal \(d\).

For \(\nu=\lambda\), the added horizontal strip is the
new bottom row of length \(r\). Thus
\[
 \lambda'_j-\mu'_j=
 \begin{cases}
 1,&1\leq j\leq r,\\
 0,&j>r.
 \end{cases}
\]
In the Pieri coefficient, the only nontrivial factor
comes from the right endpoint \(j=r\) of this interval.
Consequently, the coefficient of \(P_\lambda\) is
\[
 f_{\mu,(r)}^{\lambda}(\zeta_p)
 =\frac{1-\zeta_p^{m_r(\lambda)}}{1-\zeta_p}
 =[m_r(\lambda)]_{\zeta_p}.
\]
Since \(\lambda\) is \(p\)-regular,
\(1\leq m_r(\lambda)<p\), and this coefficient is
a unit in \(O_p\).

Finally, the full specialized \(P\)-family is an
\(O_p\)-basis of the symmetric functions
\cite[Chapter~III, (2.7)]{Macdonald}.
Since \(P_\mu P_r\in\mathcal B_p\), all coefficients
of nonregular \(P_\nu\) in its expansion vanish.
Every remaining term other than \(P_\lambda\) strictly
dominates \(\lambda\), and hence has already been
generated. Subtracting these terms and dividing by
\([m_r(\lambda)]_{\zeta_p}\) gives \(P_\lambda\).
This completes the induction.
\end{proof}

\begin{proposition}[The dual-lattice inclusion]\label{prop:prime-inclusion}
Multiplication by every \(R_\lambda^{(p)}\), \(\lambda\in\Reg_p\), preserves
\(\KK_{p,O}\), and
\[
                         \LL_{p,O}^{\#}
                         \subseteq\KK_{p,O}.
\]
\end{proposition}

\begin{proof}
Applying \(\tau\) to Lemma~\ref{lem:prime-one-row-generation} expresses
each \(R_\lambda^{(p)}\) as an \(O_p\)-polynomial in the \(R_r^{(p)}\).
Their multiplication operators preserve \(\KK_{p,O}\)
by~\eqref{eq:one-row-action} and Theorem~\ref{thm:intro-universal}\textup{(ii)}.
Applying these operators to
\(v_{\Lambda_0}=1\) puts every \(R_\lambda^{(p)}\) in
\(\KK_{p,O}\).  Lemma~\ref{lem:localized-reduced-dual} gives the displayed
inclusion.
\end{proof}

\subsection{Discriminants in principal degree}

Fix an integer \(d\geq0\). By Legendre's formula, the exponent
\(\delta_p(d)\) in~\eqref{eq:all-degree-Gram} can be written as
\[
 \delta_p(d)=\sum_{\rho\in\CReg_p(d)}
         \sum_{\substack{j\geq1\\p\nmid j}}
                    v_p(m_j(\rho)!).
\]
Indeed,
\[
 v_p(m!)=\sum_{k\geq1}\left\lfloor\frac{m}{p^k}\right\rfloor,
\]
and every part of a partition in \(\CReg_p(d)\) is prime to \(p\).
For a free full \(O_p\)-lattice, its discriminant ideal is the
fractional ideal generated by the determinant of its Gram matrix
in any \(O_p\)-basis.

\begin{lemma}[Hall--Littlewood discriminant]
\label{lem:HL-discriminant}
The discriminant ideal of the degree-\(d\) dual
Hall--Littlewood lattice is
\[
 \operatorname{disc}\bigl(\LL_{p,O}^{\#}(d)\bigr)
 =(p)^{\delta_p(d)}.
\]
\end{lemma}

\begin{proof}
Equation~\eqref{eq:all-degree-Gram} gives \(\det G_Q(d)=p^{-\delta_p(d)}\).
The \(R^{(p)}\)-basis is dual to the \(Q\)-basis with respect to the contravariant form, by
Lemma~\ref{lem:localized-reduced-dual}. Its Gram matrix is therefore \(G_Q(d)^{-1}\),
whose determinant generates \((p)^{\delta_p(d)}\).
\end{proof}

\begin{lemma}[Kostant--Garland discriminant]
\label{lem:KG-discriminant}
In principal degree \(d\),
\[
 \operatorname{disc}\bigl(\KK_{p,O}(d)\bigr)
 =(p)^{\delta_p(d)}.
\]
\end{lemma}

\begin{proof}
Let \(H_m\) be the Iwahori--Hecke algebra of the symmetric
group \(S_m\) over \(\mathbb C\) at the parameter \(\zeta_p\),
with \(H_0=\mathbb C\). By Brundan and Kleshchev
\cite[\S1, before Corollary~1]{BK}, the integral basic
module is identified with
\[
 \bigoplus_{m\geq0}K_0(\operatorname{Proj}H_m),
\]
where \(K_0(\operatorname{Proj}H_m)\) is the Grothendieck
group of finitely generated projective \(H_m\)-modules.
Under this identification, affine weight spaces correspond
to block summands, and the Shapovalov form corresponds to
the Cartan pairing
\[
 ([P],[Q])=
 \dim_{\mathbb C}\operatorname{Hom}_{H_m}(P,Q).
\]
Thus the integral lattice and pairing agree with those
considered in Lemma~\ref{lem:integral-basic-pairing}.

The vacuum corresponds to the class at \(m=0\). In the
highest-weight convention, \(f_i\) acts by the residue-\(i\)
summand of induction from \(H_m\) to \(H_{m+1}\);
see \cite[Lemmas~8.8(ii) and~8.10]{Grojnowski}.
Consequently, a word of length \(d\) in the \(f_i\)'s
applied to the vacuum belongs to
\(K_0(\operatorname{Proj}H_d)\). Since these words span
the principal-degree-\(d\) component over \(\Q\), the rational isomorphism preserves degrees.
Both integral groups are graded direct sums, so intersecting
the corresponding rational summands with the integral lattices gives
\[
 V_{\mathbb Z}(\Lambda_0)(d)
 \cong K_0(\operatorname{Proj}H_d).
\]

The algebra \(H_d\) decomposes into blocks, and there
are no homomorphisms between projective modules belonging
to distinct blocks. Hence its Cartan matrix is block
diagonal, with blocks corresponding to the affine
weight spaces in principal degree \(d\). By the
identification above, these blocks are precisely the
Gram matrices of the contravariant form on those
weight spaces. Therefore the determinant of the full
Cartan matrix is the Gram determinant in principal
degree \(d\).

For \(d\geq1\), the Cartan determinant formula of
Bessenrodt, Olsson and Stanley
\cite[Corollaries~2 and~3]{BOS} gives
\[
 \det C(H_d)=p^{\delta_p(d)},
\]
where the class-regular defect number in their formula
is precisely \(\delta_p(d)\) from
\eqref{eq:all-degree-Gram}. For \(d=0\), the vacuum has
norm one and \(\delta_p(0)=0\). Extending scalars from
\(\mathbb Z\) to \(O_p\) gives the asserted
discriminant ideal.
\end{proof}

\begin{proof}[Proof of Theorem~\ref{thm:intro-prime-lattice}]
Fix \(d\geq0\).  The two lattices in the inclusion
\(\LL_{p,O}^{\#}(d)\subseteq\KK_{p,O}(d)\) of
Proposition~\ref{prop:prime-inclusion} are free of the same rank: the
first has the \(R^{(p)}\)-basis of Lemma~\ref{lem:localized-reduced-dual}, while 
the second is obtained from the free degree-\(d\) integer lattice of
Lemma~\ref{lem:basic-admissible} by extension of scalars.

Let \(A\) be the matrix of this inclusion in \(O_p\)-bases, and
let \(G_1,G_2\) be the Gram matrices of the smaller and larger
lattices, respectively.  Then \(G_1=A^{\mathsf T}G_2A\).
By Lemmas~\ref{lem:HL-discriminant} and~\ref{lem:KG-discriminant},
\(\det G_1\) and \(\det G_2\) generate the same nonzero ideal, so
their ratio \((\det A)^2\) is a unit of \(O_p\).
Thus \(\det A\) is a unit and the inclusion is an isomorphism.
This proves the lattice equality in every degree, with the stated
basis given by Lemma~\ref{lem:localized-reduced-dual}.
\end{proof}

\begin{example}[One-row generation at \(n=4\)]
Set \(n=4\) and evaluate the Hall--Littlewood functions at
\(\zeta_4=\mathrm i\). The degree-two Pieri formula gives
\[
 P_1^2=P_2+(1+\mathrm i)P_{(1,1)}.
\]
Applying \(\tau\), we obtain
\[
 (R_1^{(4)})^2
 =R_2^{(4)}+(1+\mathrm i)R_{(1,1)}^{(4)}.
\]
Hence the degree-two component of
\(O_4[R_1^{(4)},R_2^{(4)},\ldots]\), generated by
\(R_2^{(4)}\) and \((R_1^{(4)})^2\), has basis \(R_2^{(4)}\) and \((1+\mathrm i)R_{(1,1)}^{(4)}\).
By Lemma~\ref{lem:localized-reduced-dual},
\[
 \LL_{4,O}^{\#}(2)\big/
 \bigl(O_4[R_1^{(4)},R_2^{(4)},\ldots]\bigr)(2)
 \cong O_4/(1+\mathrm i)\ne0,
\]
since \(1+\mathrm i\) has norm \(2\) in \(\mathbb Z[\mathrm i]\).
Thus integral one-row generation can fail at composite order.
This does not decide whether
\(\KK_{4,O}=\LL_{4,O}^{\#}\).
\end{example}

\section{The Schur \texorpdfstring{\(Q\)}{Q}-lattice and spin representations}
\label{sec:schur-spin}

When \(n=2\), Theorem~\ref{thm:intro-prime-lattice}
describes the integral affine lattice in Schur \(Q\)-coordinates.
Over \(\mathbb Z[1/2]\), the coefficients of the exponential
\(\mathscr E_{V,1}(u)\) on the basic module \(V\) admit
an interpretation in terms of induction operators for
spin representations of symmetric groups.

\subsection{The Schur \texorpdfstring{\(Q\)}{Q}-lattice at \texorpdfstring{\(n=2\)}{n=2}}
\label{subsec:schur-lattices}

Here \(\zeta_2=-1\), \(K_2=\Q\), \(O_2=\Z\), and
\(A=O_2^\circ=\Z[1/2]\). The power-sum basis of
\(\Gamma_\Q=\Q[p_1,p_3,p_5,\ldots]\) is indexed by
partitions with odd parts. The Schur \(Q\)-functions
\(Q_\lambda=Q_\lambda(X;-1)\), on the other hand, are
indexed by strict partitions. Write
\(\mathcal L_{Q,\Z}=\LL_{2,O}\) for their
\(\Z\)-span and
\(\mathcal L_{Q,A}=A\otimes_\Z\mathcal L_{Q,\Z}\).

In these coordinates,~\eqref{eq:general-Fock-normalization}
reads
\[
 B_{-m}=2p_m,\qquad
 B_m=\frac m2\frac{\partial}{\partial p_m}
 \qquad(m>0\text{ odd}).
\]
For strict \(\lambda\), each part contributes a single
factor of two to \(b_\lambda(-1)\), so
\(P_\lambda(X;-1)=2^{-\ell(\lambda)}Q_\lambda.\)
Thus
\[
 R_\lambda^{(2)}
 =2^{-\ell(\lambda)}\tau_{-1}(Q_\lambda),
\]
where \(\tau_{-1}(p_m)=2p_m\) for odd \(m\).
Theorem~\ref{thm:intro-prime-lattice} gives
\(\KK_{2,O}=\mathcal L_{Q,\Z}^{\#}
   =\bigoplus_{\lambda\in\Reg_2}
     \Z R_\lambda^{(2)}.\)

The dual is taken with respect to the contravariant form.
By~\eqref{eq:reduced-pairings}, the squared norm of
\(p_\rho\) is \(z_\rho/4^{\ell(\rho)}\), rather than
\(z_\rho/2^{\ell(\rho)}\) for the Hall pairing.
Write \(Q_0=1\) and \(Q_r=Q_{(r)}\) for \(r>0\).
The one-row series is
\[
 Q(u)=\sum_{r\geq0}Q_ru^r
 =\exp\left(
 2\sum_{\substack{m>0\\m\text{ odd}}}
 p_m\frac{u^m}{m}\right).
\]
In degree two the only strict partition is \((2)\), and
\[
 Q_2=2p_1^2,\qquad
 (Q_2,Q_2)=4(p_1^2,p_1^2)
 =4\cdot\frac{2}{4^2}=\frac12.
\]
Consequently, its dual basis element is
\(R_2^{(2)}
 =\frac{\tau_{-1}(Q_2)}2
 =2Q_2.\)
Thus
\[
 \KK_{2,O}(2)=2\Z Q_2,
 \qquad
 \mathcal L_{Q,\Z}(2)=\Z Q_2.
\]

\begin{remark*}
Allowing skew shapes does not enlarge the \(\Z\)-span of the
Schur \(Q\)-functions. In two independent alphabets \(X,Y\),
\(Q_{\lambda/\mu}(X)\) is the coefficient of \(Q_\mu(Y)\)
in \(Q_\lambda(X,Y)\). Since power sums add, the one-row
series on \(X,Y\) satisfies
\(Q(u;X,Y)=Q(u;X)Q(u;Y).\)
Hence each coefficient belongs to
\(\mathcal L_{Q,\Z}\otimes_\Z\mathcal L_{Q,\Z}\).
Moreover, the integral Pfaffian formula for Schur
\(Q\)-functions expresses every \(Q_\lambda\) as an
integral polynomial in the one-row functions \(Q_r\)
(see \cite[Chapter~III, \S8]{Macdonald}).
Consequently, \(Q_\lambda(X,Y)\) belongs to the same
tensor product, and its coefficients in the \(Q_\mu(Y)\)
basis belong to \(\mathcal L_{Q,\Z}\).
Conversely, every \(Q_\lambda\) occurs as
\(Q_{\lambda/\varnothing}\).
\end{remark*}

After inverting \(2\), Theorem~\ref{thm:intro-localized-lattice}
gives
\(\KK_2^\circ=\mathcal L_{Q,A}
             =\mathcal L_{Q,A}^{\#}.\)
By Corollary~\ref{cor:intro-localized-stability}, every
real-root divided power \(x_\beta^{(r)}\) and every
Cartan binomial \(\binom{\eta}{r}\), with
\(\eta\in\mathfrak h_\Z\) and \(r\geq0\), preserves
this lattice.

\subsection{The spin characteristic map and induction}
\label{subsec:schur-spin-induction}

For \(d\geq0\), let \(\operatorname{Cl}_d\) be the complex
Clifford superalgebra generated by odd elements
\(c_1,\ldots,c_d\), subject to
\[
 c_i^2=1,\qquad c_ic_j=-c_jc_i\quad(i\ne j).
\]
The symmetric group \(\mathfrak S_d\) acts on
\(\operatorname{Cl}_d\) by permuting its generators. Set
\[
 \mathcal H_d=\operatorname{Cl}_d\rtimes
 \mathbb C\mathfrak S_d,\qquad \mathcal H_0=\mathbb C.
\]
Let \(R_d^-\) be the Grothendieck group of finite-dimensional
\(\mathcal H_d\)-supermodules, allowing isomorphisms of either
parity, and put
\(R^-=\bigoplus_{d\geq0}R_d^-.\)
The product on \(R^-\) is induction from
\(\mathcal H_a\widehat\otimes\mathcal H_b\) to
\(\mathcal H_{a+b}\), using the first \(a\) and last \(b\)
Clifford generators, respectively. Here
\(\widehat\otimes\) denotes the graded tensor product
\cite[\S\S2.2, 3.3]{WanWang}.

J\'ozefiak constructed the spin characteristic map using
negative supermodules for a double cover of the
hyperoctahedral groups
\cite[\S3, Corollaries~8--9]{Jozefiak1990}.
In the Hecke--Clifford convention of Wan and Wang, it gives
an isomorphism of graded algebras
\[
 \operatorname{ch}^-:
 \mathbb Q\otimes_{\mathbb Z}R^-
 \longrightarrow
 \mathbb Q[p_1,p_3,p_5,\ldots].
\]
The simple classes \([D^\lambda]\) in degree \(d\) are
indexed by strict partitions \(\lambda\) of \(d\), and
\cite[Theorems~3.5--3.6 and (3.14)]{WanWang} gives
\[
 \operatorname{ch}^-([D^\lambda])
 =2^{-\lfloor\ell(\lambda)/2\rfloor}Q_\lambda.
\]
Since the simple classes form a \(\mathbb Z\)-basis and the
displayed powers of two are units in
\(A=\mathbb Z[1/2]\), the characteristic map restricts to
an isomorphism of graded \(A\)-algebras
\[
 \operatorname{ch}^-_A:
 R^-_A:=A\otimes_{\mathbb Z}R^-
 \xrightarrow{\sim}\mathcal L_{Q,A}.
\]

Let \(b_d\in R_d^-\) be the class of the basic spin
module \(\operatorname{Cl}_d\), on which the Clifford
algebra acts by left multiplication and \(\mathfrak S_d\)
acts by permuting the generators. Put \(b_0=1\).
By \cite[Lemma~3.1 and the proof of Theorem~3.5]{WanWang},
its spin characteristic is
\(\operatorname{ch}^-(b_d)=Q_d,\)
where \(Q_0=1\) and \(Q_d=Q_{(d)}\) for \(d>0\).

Consequently, if
\[
 Q(u)=\sum_{d\geq0}Q_du^d,
\]
then multiplication by \(Q(u)\) corresponds under the
characteristic map to the series of induction operators
\[
 \mathsf I(u)r=\sum_{d\geq0}(b_dr)u^d,
 \qquad r\in R^-_A.
\]
More precisely,
\(\operatorname{ch}^-_A\bigl(\mathsf I(u)r\bigr)
 =Q(u)\operatorname{ch}^-_A(r).\)

On the basic module \(V\), the Fock realization gives
\(B_{-m}=2p_m\) for odd \(m>0\). Hence
\[
\begin{aligned}
 \mathscr E_{V,1}(u)
 =\exp\left(
   \sum_{\substack{m>0\\m\text{ odd}}}
   B_{-m}\frac{u^m}{m}\right)=\exp\left(
   2\sum_{\substack{m>0\\m\text{ odd}}}
   p_m\frac{u^m}{m}\right)
 =Q(u).
\end{aligned}
\]
Thus, under the identification
\(\operatorname{ch}^-_A:R^-_A\cong
\mathcal L_{Q,A}=\mathcal K_2^\circ\), the induction
series is precisely \(\mathscr E_{V,1}(u)\).
By Theorem~\ref{thm:intro-localized-lattice},
transporting the principal action gives \(R^-_A\) the
structure of a cyclic
\(A\otimes_{\mathbb Z}U_{\mathbb Z}
(\widehat{\mathfrak{sl}}_2^{\prime})\)-module,
with the degree-zero unit corresponding to the vacuum.

In contrast, the cyclotomic exponential
\(\mathscr G_{V,1}(u)\) acts by multiplication by
\(Q(u)^2\). Indeed,
\[
 Z_{2,1}(u)=Z_2(u)-Z_2(-u)=2Z_2(u),
\]
so its exponent is twice that of
\(\mathscr E_{V,1}(u)\).

Finally, put
\[
 s=(1-u^2t^{-1})^{-1/2},
\]
where the square root is expanded with constant term one,
and let \(\mathsf d_{1,V}(s)\) denote the lift of
\(\operatorname{diag}(s,s^{-1})\) constructed in
Section~\ref{sec:gauss-factorizations}.
We shall use this diagonal operator in relating the
induction series to the lifted Gauss factorization.

\begin{proposition}\label{prop:rank-one-spin-induction}
On the localized Schur \(Q\)-lattice \(\mathcal L_{Q,A}\),
\[
 \operatorname{ch}^-_A\,\mathsf I(u)\,(\operatorname{ch}^-_A)^{-1}
 =\mathscr E_{V,1}(u)
 =\mathsf x_{21,V}(u)\,\mathsf d_{1,V}(s)\,\mathsf x_{12,V}(ut^{-1}).
\]
\end{proposition}

\begin{proof}
For \(r\in R^-_A\), multiplicativity gives
\(\operatorname{ch}^-_A(b_d r)=Q_d\operatorname{ch}^-_A(r)\),
also for \(d=0\) since \(b_0\) is the unit and \(Q_0=1\).
Summing in \(d\) gives multiplication by \(Q(u)\), hence the first
equality.

For \(n=2\), formula~\eqref{eq:single-matrix} has the Gauss
decomposition
\[
 \exp\bigl(\rho_{\mathrm{std}}Z_2(u)\bigr)
  =s\begin{pmatrix}1&ut^{-1}\\ u&1\end{pmatrix}
  =\begin{pmatrix}1&0\\ u&1\end{pmatrix}
   \begin{pmatrix}s&0\\ 0&s^{-1}\end{pmatrix}
   \begin{pmatrix}1&ut^{-1}\\ 0&1\end{pmatrix}.
\]
Indeed \(s^{-2}=1-u^2t^{-1}\), and \(s\) has coefficients in
\(A[t^{-1}]\) by the binomial expansion.  These are the lower,
diagonal and upper factors in the order of
Proposition~\ref{prop:integral-Gauss-lift}.  The coefficients of
\(Z_2(u)\) are scalar multiples of commuting negative modes, so
Corollary~\ref{cor:exponential-Gauss-lift} identifies the lifted
matrix factorization with \(\mathscr E_{V,1}(u)\).
\end{proof}

\section*{Acknowledgments}

N.J.\ is partially supported by the Simons Foundation
(No.~\mbox{MP-TSM-00002518}). 
N.L.\ is supported by the National Natural Science Foundation of China (No.~12626701), the Beijing Natural Science Foundation
(No.~1264053) and the Fundamental Research Funds for the Central Universities
(No.~JZ2026HGTS0237).
The authors developed the main
mathematical ideas and used OpenAI (\texttt{gpt-6.2-astra}) to discuss and review the proofs. The authors take full responsibility for the paper.


\begin{thebibliography}{KKLW81}\frenchspacing

\bibitem[BOS05]{BOS}
C.~Bessenrodt, J.~B. Olsson, and R.~P. Stanley,
\emph{Properties of some character tables related to the symmetric groups},
J. Algebraic Combin. \textbf{21} (2005),~163--177.

\bibitem[BK02]{BK}
J.~Brundan and A.~Kleshchev,
\emph{Cartan determinants and Shapovalov forms},
Math. Ann. \textbf{324} (2002),~431--449.

\bibitem[CG03]{CarboneGarland}
L.~Carbone and H.~Garland,
\emph{Existence of lattices in Kac--Moody groups over finite fields},
Commun. Contemp. Math. \textbf{5} (2003),~813--867.

\bibitem[CJ01]{ChariJing}
V.~Chari and N.~Jing,
\emph{Realization of level one representations of
\(U_q(\widehat{\mathfrak g})\) at a root of unity},
Duke Math. J. \textbf{108} (2001),~183--197.

\bibitem[Gar78]{Garland}
H.~Garland,
\emph{The arithmetic theory of loop algebras},
J. Algebra \textbf{53} (1978),~480--551.

\bibitem[Gro99]{Grojnowski}
I.~Grojnowski,
\emph{Affine \(\widehat{\mathfrak{sl}}_p\) controls the modular representation
theory of the symmetric group and related Hecke algebras},
\href{https://arxiv.org/abs/math/9907129}{arXiv:math/9907129} [math.RT], 1999.

\bibitem[HJ22]{HuangJing}
H.~Huang and N.~Jing,
\emph{Lattice structure of modular vertex algebras},
J. Algebra \textbf{592} (2022),~\mbox{1--17}.

\bibitem[JJ26]{JiangJing}
Z.~Jiang and N.~Jing,
\emph{Integral forms of twisted quantum affine algebras and quantum Frobenius},
\href{https://arxiv.org/abs/2610.36605}{arXiv:2610.36605} [math.QA], 2026.

\bibitem[Jin00]{Jing2000}
N.~Jing,
\emph{Symmetric polynomials and \(U_q(\widehat{\mathfrak{sl}}_2)\)},
Represent. Theory \textbf{4} (2000),~46--63.

\bibitem[Joz90]{Jozefiak1990}
T.~J\'ozefiak,
\emph{A class of projective representations of hyperoctahedral groups
and Schur \(Q\)-functions},
in \emph{Topics in Algebra, Part~2}, Banach Center Publ., vol.~26,
PWN, Warsaw, 1990, pp.~317--326.

\bibitem[KKLW81]{KKLW}
V.~G. Kac, D.~A. Kazhdan, J.~Lepowsky, and R.~L. Wilson,
\emph{Realization of the basic representations of the Euclidean Lie
algebras},
Adv. Math. \textbf{42} (1981),~83--112.

\bibitem[Kos66]{Kostant}
B.~Kostant,
\emph{Groups over \(\mathbb Z\)},
in \emph{Algebraic Groups and Discontinuous Subgroups}
(Boulder, Colo., 1965), Proc. Sympos. Pure Math., vol.~9,
Amer. Math. Soc., Providence, RI, 1966, pp.~90--98.

\bibitem[LW78]{LW}
J.~Lepowsky and R.~L. Wilson,
\emph{Construction of the affine Lie algebra \(A_1^{(1)}\)},
Comm. Math. Phys. \textbf{62} (1978),~43--53.

\bibitem[Mac95]{Macdonald}
I.~G. Macdonald,
\emph{Symmetric Functions and Hall Polynomials}, 2nd ed.,
Oxford Mathematical Monographs, Oxford University Press, New York, 1995.

\bibitem[Mit85]{Mitzman}
D.~Mitzman,
\emph{Integral Bases for Affine Lie Algebras and Their Universal
Enveloping Algebras},
Contemp. Math., vol.~40, Amer. Math. Soc.,
Providence, RI, 1985.

\bibitem[Mor65]{Morris}
A.~O. Morris,
\emph{On an algebra of symmetric functions},
Quart. J. Math. Oxford Ser. (2) \textbf{16} (1965),~53--64.

\bibitem[Pao24]{Paolini}
M.~Paolini,
\emph{Divided power integral forms of affine algebras},
\href{https://arxiv.org/abs/2409.13204v1}{arXiv:2409.13204} [math.RT], 2024.

\bibitem[Tot03]{Totaro}
B.~Totaro,
\emph{Towards a Schubert calculus for complex reflection groups},
Math. Proc. Cambridge Philos. Soc. \textbf{134} (2003),~83--93.

\bibitem[WW12]{WanWang}
J.~Wan and W.~Wang,
\emph{Lectures on spin representation theory of symmetric groups},
Bull. Inst. Math. Acad. Sin. (N.S.) \textbf{7} (2012),~91--164.

\end{thebibliography}
\end{document}